\documentclass[11pt]{amsart}
\usepackage{amsmath,amssymb,amsthm,amsxtra,graphics,enumerate} 
\usepackage{stmaryrd}
\usepackage{times}
\usepackage[margin=1.3in]{geometry}
\usepackage{comment}
\usepackage{scalerel}
\usepackage{mathrsfs}
\usepackage[linktocpage=true,hidelinks]{hyperref}

\newtheorem{thm}{Theorem}[section]

\newtheorem{cor}[thm]{Corollary}

\newtheorem{lemma}[thm]{Lemma}
\newtheorem{prop}[thm]{Proposition}

\theoremstyle{definition}
\newtheorem{defn}[thm]{Definition}

\newtheorem*{thm2}{Theorem}
\newtheorem*{cor2}{Corollary}

\newcommand\Acal{\mathcal{A}}

\newcommand\Ccal{\mathcal{C}}
\newcommand\Dcal{\mathcal{D}}

\newcommand\Tcal{\mathcal{T}}

\newcommand{\Ycal}{\mathcal{Y}}

\newcommand\Pscr{\mathscr{P}}

\newcommand{\p}{\mathbb{P}}
\newcommand{\q}{\mathbb{Q}}

\DeclareMathOperator{\cf}{cf}
\DeclareMathOperator{\cof}{cof}
\DeclareMathOperator{\dom}{dom}

\DeclareMathOperator{\col}{Col}

\DeclareMathOperator{\Suc}{Suc}
\DeclareMathOperator{\Split}{Split}

\usepackage{trimclip}

\makeatletter
\renewcommand{\sqsubset}{%
  \mathrel{\mathpalette\mysqsubset\relax}}
\newcommand{\mysqsubset}[2]{%
  \vcenter{\hbox{%
    \clipbox{0pt {.27\totalheight} 0pt 0pt}{$\m@th#1\sqsubseteq$}%
  }}}
\makeatother

\newcommand{\SC}{\textsf{SC}}

\newcommand{\res}{\upharpoonright}
\newcommand\sq{\sqsubseteq}

\makeatletter

\renewcommand{\tocsection}[3]{%
  \indentlabel{\@ifnotempty{#2}{\ignorespaces#2.\quad}}#3%
}

\def\l@section{\@tocline{1}{0pt}{0pt}{}{}}

\def\@tocline#1#2#3#4#5#6#7{%
  \relax
  \ifnum #1>\c@tocdepth
  \else
    \par
    \addpenalty\@secpenalty
    \addvspace{#2}%
    \begingroup
      \hyphenpenalty\@M
      \@ifempty{#4}{%
        \@tempdima\csname r@tocindent\number#1\endcsname\relax
      }{%
        \@tempdima#4\relax
      }%
      \parindent\z@
      \leftskip#3\relax
      \advance\leftskip\@tempdima\relax
      \rightskip\@pnumwidth plus1em
      \parfillskip-\@pnumwidth
      #5\leavevmode
      \hskip-\@tempdima
      {#6}\nobreak
      \leaders\hbox{%
        $\m@th\mkern4.5mu\hbox{.}\mkern4.5mu$%
      }\hfill
      \nobreak
      \hbox to\@pnumwidth{\@tocpagenum{#7}}\par
      \nobreak
    \endgroup
  \fi
}

\makeatother

\begin{document}

\title{The Consistency of $\textsf{CH} + \neg \textsf{SC}$}

\author{Hannes Jakob}
\address{Departamento de Matemáticas, CUNEF Universidad, Madrid, 28040, Spain}
\email{hannes.jakob@cunef.edu}

\author{John Krueger}
\address{Department of Mathematics, 
	University of North Texas, Denton, TX, USA}
\email{john.krueger@unt.edu}

\subjclass[2020]{Primary 03E35; Secondary 03E05, 03E40, 03E50}

\keywords{Side condition principle $\SC$,
Continuum Hypothesis, locally countable stationary sets,
stationary Kurepa families, club shooting, Mahlo cardinals}

\date{December 21, 2026}

\begin{abstract}
We prove that if $S \subseteq [\omega_2]^\omega$ is locally countable, then 
there exists a forcing which adds a club to the complement of $S$ and satisfies 
the $\mathbb{I}$-condition. 
Consequently, this forcing can be iterated with revised countable support 
without adding reals assuming $\textsf{CH}$. 
By iterating club shooting forcing up to a Mahlo cardinal, 
we establish the equiconsistency of the following statements: 
(1) There exists a Mahlo cardinal. 
(2) $\textsf{CH} + \neg \SC(\omega_2)$. 
Moreover, in the model which 
we construct for (2), there does not exist a stationary Kurepa family.
\end{abstract}

\maketitle


\section{Introduction}

For any regular cardinal $\kappa \ge \omega_2$, the 
\emph{side condition principle $\SC(\kappa)$} 
is the statement that there 
exists a family $\Ycal \subseteq [H(\kappa)]^\omega$ which is closed under finite intersections 
such that for stationarily many $N \in \Ycal$, for all $M \in \Ycal$, 
if $M \cap \omega_1 < N \cap \omega_1$ then $M \cap N \cap \kappa \in N$. 
This principle, which was introduced by the authors in \cite{jakobkrueger1}, is a 
useful tool for defining forcings which use finite subsets of such a family $\Ycal$ 
as side conditions. 
For example, assuming $\SC(\kappa)$, there exists a forcing 
which is strongly proper 
on a stationary set and adds $\kappa$-many Baumgartner clubs. 
Higher versions of $\SC(\kappa)$ have been used to define forcing iterations 
which use sets of uncountable models as side conditions (\cite{jk49}). 
The definition of $\SC(\kappa)$ is an abstraction of ideas from 
Mitchell's application of the square 
principle in his proof of the consistency of the triviality of the approachability 
ideal on $\omega_2$ restricted to cofinality $\omega_1$ 
(\cite{mitchellapproachable}), and the use of countable sets of 
elementary substructures as side conditions in the second author's 
proof of the consistency with \textsf{CH} that any 
two normal countably closed $\omega_2$-Aronszajn trees are club isomorphic (\cite{jk31}).

Given the demonstrated usefulness of $\SC$, an important and obvious question 
is whether this principle is simply a consequence of \textsf{ZFC}. 
Recall that a set $S \subseteq [\omega_2]^\omega$ is \emph{thin} if for all $\beta < \omega_2$, 
$| \{ a \cap \beta : a \in S \} | \le \omega_1$. 
Friedman \cite{friedmanfiniteconditions} proved that if there exists a thin stationary 
subset of $[\omega_2]^\omega$, then for any fat stationary set $A \subseteq \omega_2$ 
(\cite{ASclub}), 
there exists a forcing with finite conditions which adds a club subset of $A$ 
while preserving all cardinals. 
In this article, we prove that $\SC(\omega_2)$ implies the existence of a thin stationary set. 
Since the existence of a thin stationary set is independent of \textsf{ZFC}, this proves 
that $\SC(\omega_2)$ is independent as well. 
On the one hand, $\textsf{CH}$ implies that the entire set $[\omega_2]^\omega$ is thin, 
and on the other hand, the forcing axiom Martin's Maximum (\textsf{MM}) implies the non-existence 
of a thin stationary set (\cite{jk6}). 
In light of \textsf{CH} implying the existence of a thin stationary set, 
a natural adjustment of the above question is whether 
$\SC(\omega_2)$ is a consequence of $\textsf{CH}$.

Similar but more extreme versions of thinness were introduced earlier by 
Todor\v{c}evi\'c \cite[Section 7.6]{todorbook}. 
A set $S \subseteq [\omega_2]^\omega$ is \emph{locally countable} if for any countable 
set $b \subseteq \omega_2$, $|\Pscr(b) \cap S| \le \omega$, and is a \emph{Kurepa family} 
if for any countable set $b \subseteq \omega_2$, 
$| \{ b \cap a : a \in S \} | \le \omega$. 
Every Kurepa family is locally countable, and any locally countable set which is closed 
under initial segments is thin. 
We prove in this article that $\SC(\omega_2)$ implies the existence of a stationary Kurepa family 
which is closed under initial segments, and hence a stationary locally countable 
set which reflects at every uncountable ordinal less than $\omega_2$. 
This transfers our main question about the consistency of the negation of 
$\SC(\omega_2)$ with \textsf{CH} 
to one about stationary reflection, namely, whether 
it is consistent with \textsf{CH} that for every locally countable stationary set, 
there are stationarily many ordinals in $\omega_2 \cap \cof(\omega_1)$ at which the 
set does not reflect.

Recall that for any stationary set $A \subseteq [\omega_2]^\omega$, the \emph{club shooting 
forcing $\p(A)$} consists of countable continuous chains of sets in $A$ with a top element 
and with 
strictly increasing intersections with $\omega_1$, ordered 
by reverse extension (\cite{fengjechzapletal}). 
This forcing is $\sigma$-distributive and collapses $\omega_2$. 
We prove that if the complement of $A$ is locally countable, then $\p(A)$ has the 
$\mathbb{I}$-condition, where $\mathbb{I}$ is the singleton consisting of the 
non-stationary ideal on $\omega_2$ restricted to any fixed stationary subset of 
$\omega_2 \cap \cof(\omega_1)$. 
Consequently, forcings of this type can be iterated with revised countable support 
without adding reals, assuming \textsf{CH}. 
Now assume that $\kappa$ is a Mahlo cardinal. 
We define a forcing iteration such that for many strongly inaccessible cardinals $\mu < \kappa$, 
we force at stage $\mu$ with the above club shooting forcing which adds a 
club disjoint from a locally countable set given by a diamond sequence. 
This process yields the following main result.

\begin{thm2}
	Assume that $\kappa$ is Mahlo, $\textsf{GCH}$ holds, and 
	$\Diamond(\kappa \cap \mathrm{Inacc})$ holds. 
	Then there exists a $\kappa$-c.c.\ forcing which does not add reals, collapses 
	$\kappa$ to become $\omega_2$, and forces that for every locally countable set, there 
	are stationarily many ordinals in $\omega_2 \cap \cof(\omega_1)$ at which the 
	set does not reflect.
\end{thm2}

Since $\Box_{\omega_1}$ implies $\SC(\omega_2)$ by \cite{jakobkrueger1}, we obtain 
an equiconsistency result.

\begin{cor2}
	The following are equiconsistent:
	\begin{enumerate}
		\item There exists a Mahlo cardinal.
		\item $\textsf{CH} + \neg \SC(\omega_2)$.
	\end{enumerate}
\end{cor2}

In the model which we construct to establish (2), 
we also have that there does not exist a stationary Kurepa family.

We refer the reader to \cite[Chapter 8]{jech} for background on generalized stationarity.

\section{Properties of Thinness for Generalized Stationary Sets}

In this section, we explore several properties of thinness for stationary subsets 
of $[\omega_2]^\omega$, and connect them with the side condition principle $\SC(\omega_2)$. 

\begin{defn}
	A set $S \subseteq [\omega_2]^\omega$ is \emph{thin} if for all 
	$\beta < \omega_2$, $|\{ a \cap \beta : a \in S \}| \le \omega_1$.
\end{defn}

Friedman \cite{friedmanfiniteconditions} used the idea of a thin stationary set 
in the context of forcing with finite conditions. 
Specifically, he proved that 
if there exists a thin stationary subset of $[\omega_2]^\omega$, 
then for any fat stationary set $S \subseteq \omega_2$ there exists a cardinal-preserving 
forcing with finite conditions which adds a club subset of $S$. 
Note that if \textsf{CH} holds, then the entire set $[\omega_2]^\omega$ itself is thin. 
Martin's Maximum (\textsf{MM}) implies the non-existence of a thin stationary set, and 
the non-existence of a thin stationary set is equiconsistent 
with a Mahlo cardinal (\cite{jk6}).

More extreme versions of thinness for subsets of $[\omega_2]^\omega$ were 
introduced earlier by Todor\v{c}evi\'c (\cite[Section 7.6]{todorbook}; 
also see \cite{todorcountablesets}). 
These notions are often studied for cofinal sets, whereas our interest is primarily 
in stationary sets.

\begin{defn}
	Let $S \subseteq [\omega_2]^\omega$. 
	We say that $S$ is \emph{locally countable} 
	if for every countable set $b \subseteq \omega_2$, 
	$\Pscr(b) \cap S$ is countable.
\end{defn}

\begin{defn}
	Let $S \subseteq [\omega_2]^\omega$. 
	We say that $S$ is a \emph{Kurepa family} 
	if for every countable set $b \subseteq \omega_2$, 
	$\{ a \cap b : a \in S \}$ is countable.
\end{defn}

Clearly, any Kurepa family is locally countable.

\begin{thm}[Todor\v{c}evi\'c ({\cite[Corollary 7.6.22]{todorbook}})]
	There exists a cofinal set $S \subseteq [\omega_2]^\omega$ which is a 
	Kurepa family.
\end{thm}

\begin{lemma} \label{Lemma: locally countable thin}
	If $S \subseteq [\omega_2]^\omega$ is locally countable and closed under 
	initial segments, then $S$ is thin.
\end{lemma}

\begin{proof}
	Let $\beta < \omega_2$. 
	Since $S$ is closed under initial segments, 
	$\{ a \cap \beta : a \in S \} \cap [\omega_2]^\omega = \Pscr(\beta) \cap S$.  
	Fix a $\subseteq$-increasing sequence of countable sets $\langle a_i : i < \omega_1 \rangle$ 
	with union equal to $\beta$. 
	Then $\Pscr(\beta) \cap S = 
	\bigcup \{ \Pscr(a_i) \cap S : i < \omega_1 \}$, which is a union of 
	countable sets and hence has size at most $\omega_1$.
\end{proof}

It turns out there always exists a stationary locally countable set, and in fact one 
which is quite canonical.

\begin{prop}
	There exists a stationary locally countable set $S \subseteq [\omega_2]^\omega$ 
	which remains stationary and locally countable in any outer model with the 
	same $\omega_1$ and $\omega_2$.
\end{prop}

\begin{proof}
	For each uncountable 
	ordinal $\alpha \in \omega_2 \cap \cof(\omega)$, fix a $\subseteq$-increasing 
	and continuous sequence $\langle b(\alpha,i) : i < \omega_1 \rangle$ of 
	countable subsets of $\alpha$ with union $\alpha$ satisfying:
	\begin{enumerate}
		\item for all $i < \omega_1$, $b(\alpha,i) \cap \omega_1 \in \omega_1$ 
		and $\sup(b(\alpha,i)) = \alpha$;
		\item for all $i < j < \omega_1$, $b(\alpha,i) \cap \omega_1 < b(\alpha,j) \cap \omega_1$.
	\end{enumerate}
	Define $S = \{ b(\alpha,i) : \alpha \in \omega_2 \cap \cof(\omega), \ 
	\alpha \ge \omega_1, \ i < \omega_1 \}$. 
	Observe that the function which maps any $b \in S$ to the pair 
	$\langle b \cap \omega_1,\sup(b) \rangle$ is injective. 
	Namely, if $b \ne c$ are in $S$ and $\sup(b) = \sup(c) = \alpha$, then 
	for some $i \ne j$, $b = b(\alpha,i)$ and $c = b(\alpha,j)$. 
	Without loss of generality, $i < j$, and hence $b \cap \omega_1 < c \cap \omega_1$.

	If $F : [\omega_2]^{<\omega} \to \omega_2$ is a function, then for some uncountable 
	$\alpha \in \omega_2 \cap \cof(\omega)$, 
	$\alpha$ is closed under $F$. 
	Since $\{ b(\alpha,i) : i < \omega_1 \}$ is a club in $[\alpha]^\omega$, for some 
	$i < \omega_1$, $b(\alpha,i)$ is closed under $F$. 
	This proves that $S$ is stationary. 
	Suppose that $c \subseteq \omega_2$ is countable. 
	By enlarging $c$ if necessary, we may assume that $c \cap \omega_1$ is an ordinal. 
	Consider $\alpha$ and $i$ such that $b(\alpha,i) \subseteq c$. 
	Then $\alpha \in c \cup \lim(c)$ and $b(\alpha,i) \cap \omega_1 \le c \cap \omega_1$. 
	Since $c \cup \lim(c)$ and $c \cap \omega_1$ are countable and the function 
	mapping any $b \in S$ to 
	$\langle b \cap \omega_1,\sup(b) \rangle$ is injective, 
	there are only countably many such $\alpha$ and $i$. 
	So $\Pscr(c) \cap S$ is countable. 
	Now if $W$ is an outer model of $V$ such that $\omega_1^V = \omega_1^W$ and 
	$\omega_2^V = \omega_2^W$, then $S$ satisfies exactly the same definition in $W$ 
	as in $V$, so $S$ is stationary and locally 
	countable in $W$.
\end{proof}

On the other hand, we see next that 
the existence of a stationary Kurepa family implies the existence of a 
thin stationary subset of $[\omega_2]^\omega$, and hence is independent of \textsf{ZFC}.

\begin{lemma} \label{Lemma: Kurepa initial}
	Suppose that $S \subseteq [\omega_2]^\omega$ is a Kurepa family. 
	Then the closure of $S$ under initial segments is also a Kurepa family.
\end{lemma}

\begin{proof}
	Let $S^* = \{ a \cap \beta : a \in S, \ \beta < \omega_2 \} \cap [\omega_2]^\omega$. 
	Consider a countable set $b \subseteq \omega_2$. 
	Since $S$ is a Kurepa family, the set $\{ a \cap b : a \in S \}$ is countable. 
	Now the set $\{ c \cap b : c \in S^* \}$ is a subset of 
	$$
	\{ a \cap \beta \cap b : a \in S, \ \beta \in b \cup \lim(b) \cup \{ \omega_2 \} \}.
	$$
	Since $b \cup \lim(b) \cup \{ \omega_2 \}$ 
	and $\{ a \cap b : a \in S \}$ are both countable, 
	so is $\{ c \cap b : c \in S^* \}$.
\end{proof}

\begin{lemma}
	If there exists a stationary Kurepa family, then there 
	exists a thin stationary subset of $[\omega_2]^\omega$.
\end{lemma}

\begin{proof}
	If there exists a stationary Kurepa family, then by Lemma \ref{Lemma: Kurepa initial} 
	there exists a stationary Kurepa family which is closed under initial segments. 
	Since every Kurepa family is locally countable, there exists a stationary 
	locally countable subset of 
	$[\omega_2]^\omega$ which is closed under initial segments. 
	By Lemma \ref{Lemma: locally countable thin}, 
	there exists a thin stationary subset of $[\omega_2]^\omega$.
\end{proof}

The following principle was introduced in \cite{jakobkrueger1}.

\begin{defn}
	Let $\kappa \ge \omega_2$ be regular. 
	Define $\SC(\kappa)$ to be the statement that there exists a set 
	$\Ycal \subseteq [H(\kappa)]^\omega$ such that:
	\begin{enumerate}
		\item for all $N \in \Ycal$, $N \cap \omega_1 \in \omega_1$;
		\item $\Ycal$ is closed under finite intersections;
		\item there are stationarily many $N \in \Ycal$ such that for all $M \in \Ycal$, 
		if $M \cap \omega_1 < N \cap \omega_1$ then $M \cap N \cap \kappa \in N$.
	\end{enumerate}
\end{defn}

Note that if $\omega_2 \le \kappa < \lambda$ are regular, 
then $\SC(\lambda)$ implies $\SC(\kappa)$. 
In particular, $\SC(\omega_2)$ is the weakest instance of $\SC$.

\begin{prop} \label{Prop: SC implies Kurepa family}
	If $\SC(\omega_2)$ holds, then there exists a stationary Kurepa family.
\end{prop}

\begin{proof}
	Fix a set $\Ycal \subseteq [H(\omega_2)]^\omega$ which witnesses that 
	$\SC(\omega_2)$ holds. 
	Let $\unlhd$ be a well-ordering of $H(\omega_2)$. 
	Define 
	$$
	S = \{ M \cap \omega_2 : M \in \Ycal, \ 
	M \prec (H(\omega_2),\in,\unlhd) \}.
	$$
	The fact that $\Ycal$ is stationary in $[H(\omega_2)]^\omega$ implies 
	that $S$ is stationary in $[\omega_2]^\omega$. 
	We claim that $S$ is a Kurepa family. 
	So consider a countable set $b \subseteq \omega_2$. 
	Fix some $N \in \Ycal$ 
	such that 
	$N \prec {(H(\omega_2),\in,\unlhd)}$, $b \in N$, and for all $M \in \Ycal$, 
	if $M \cap \omega_1 < N \cap \omega_1$ then $M \cap N \cap \omega_2 \in N$.

	We claim that $\{ a \cap b : a \in S \}$ is a subset of $N$ and hence is countable, 
	which finishes the proof. 
	So let $a \in S$, and we show that $a \cap b \in N$. 
	Fix $M \in \Ycal$ such that $M \prec (H(\omega_2),\in,\unlhd)$ and $a = M \cap \omega_2$. 
	Then $a \cap b = M \cap b$. 
	First, assume that $M \cap \omega_1 < N \cap \omega_1$. 
	Then $M \cap N \cap \omega_2 \in N$. 
	Since $b \in N$ is countable, $b \subseteq N$. 
	So $M \cap b = (M \cap N \cap \omega_2) \cap b$, which is in $N$. 

	Secondly, assume that $N \cap \omega_1 \le M \cap \omega_1$. 
	We claim that $M \cap b$ is an initial segment of $b$. 
	So let $\xi \in M \cap b$ and $\gamma \in b \cap \xi$, 
	and we show that $\gamma \in M$. 
	Since $b \in N$, $\xi \in M \cap N \cap \omega_2$. 
	Let $f : \omega_1 \to \xi$ be the $\unlhd$-least surjection of $\omega_1$ onto $\xi$. 
	Then $f \in M \cap N$. 
	Let $i < \omega_1$ be least such that $f(i) = \gamma$. 
	Then $i \in N \cap \omega_1 \subseteq M$, so $f(i) = \gamma \in M$. 
	This completes the proof that $M \cap b$ is an initial segment of $b$. 
	Since $N$ contains all of the initial segments of $b$ by elementarity, 
	$a \cap b = M \cap b \in N$.
\end{proof}

We use the following easy observation.

\begin{lemma}[{\cite[Lemma 2.1]{jk6}}] \label{Lemma: initial segments}
	If $S \subseteq [\omega_2]^\omega$ is stationary and closed under initial segments, 
	then for every uncountable ordinal $\beta < \omega_2$, $S \cap [\beta]^\omega$ 
	is stationary in $[\beta]^\omega$.
\end{lemma}

\begin{prop} \label{Prop: SC implies thin}
	Assume $\SC(\omega_2)$. 
	Then there exists a stationary subset of $[\omega_2]^\omega$ which is thin, 
	locally countable, closed under initial segments, 
	and reflects at every uncountable ordinal in $\omega_2$.
\end{prop}

\begin{proof}
	Assuming $\SC(\omega_2)$, Lemma \ref{Lemma: Kurepa initial} and 
	Proposition \ref{Prop: SC implies Kurepa family} imply that there exists 
	a locally countable stationary set $S \subseteq [\omega_2]^\omega$ which is closed 
	under initial segments. 
	By Lemma \ref{Lemma: locally countable thin}, $S$ is thin. 
	By Lemma \ref{Lemma: initial segments}, $S$ 
	reflects at every uncountable ordinal in $\omega_2$.
\end{proof}

\begin{cor} \label{Cor: Mahlo iff not SC}
	The following statements are equiconsistent.
	\begin{enumerate}
		\item There exists a Mahlo cardinal.
		\item $\SC(\omega_2)$ fails.
	\end{enumerate}
\end{cor}

\begin{proof}
	By work of Friedman and Krueger \cite{jk6}, the consistency of a Mahlo cardinal 
	implies the consistency of the non-existence of a thin stationary subset of 
	$[\omega_2]^\omega$. 
	By Proposition \ref{Prop: SC implies thin} we are done. 
	Conversely, by Theorem 5.2 of \cite{jakobkrueger1}, $\Box_{\omega_1}$ implies $\SC(\omega_2)$. 
	So if $\SC(\omega_2)$ fails, then $\Box_{\omega_1}$ fails and hence $\omega_2$ 
	is a Mahlo cardinal in $L$.
\end{proof}

As previously noted, if \textsf{CH} holds then the set $[\omega_2]^\omega$ is thin. 
So it is consistent that a thin stationary set is club. 
In contrast, locally countable sets cannot contain clubs. 
This fact follows immediately from the following theorem of Baumgartner and Taylor.

\begin{thm}[{\cite[Theorem 3.2(a)]{baumgartnertaylor}}] \label{B and T}
	For any club set $\Ccal \subseteq [\omega_2]^\omega$, 
	there exists a countable set $A \subseteq \omega_2$ 
	such that $\Pscr(A) \cap \Ccal$ has size $2^\omega$.
\end{thm}

\begin{prop}
	Suppose that $S \subseteq [\omega_2]^\omega$ is locally countable. 
	Then $S$ does not contain a club.
\end{prop}

\begin{prop}
	Suppose that $\Ycal \subseteq [H(\omega_2)]^\omega$ witnesses that 
	$\SC(\omega_2)$ holds. 
	Then $[H(\omega_2)]^\omega \setminus \Ycal$ is stationary.
\end{prop}

\begin{proof}
	Let $F : H(\omega_2)^{<\omega} \to H(\omega_2)$ be a function, and we show that 
	there is a member of $[H(\omega_2)]^\omega \setminus \Ycal$ which is closed under $F$.  
	Fix a well-ordering $\unlhd$ of $H(\omega_2)$. 
	Define $\Dcal \subseteq [H(\omega_2)]^\omega$ 
	as the club set of all 
	countable elementary substructures of $\Acal = (H(\omega_2),\in,\unlhd)$. 
	Let $\Ccal$ be the club set of $a \in [\omega_2]^\omega$ such that 
	the closure of $a$ under $F$ and the Skolem functions of $\Acal$ 
	intersected with $\omega_2$ is equal to $a$. 
	Applying Theorem \ref{B and T}, 
	fix a countable set $A \subseteq \omega_2$ such that 
	$\Pscr(A) \cap \Ccal$ has size $2^\omega$. 
	Note that $(\Ycal \cap \Dcal) \res \omega_2$ is equal to the set 
	$$
	\{ M \cap \omega_2 
	: M \in \Ycal, \ M \prec (H(\omega_2),\in,\unlhd) \},
	$$
	which by the proof of Proposition \ref{Prop: SC implies Kurepa family} is 
	a Kurepa family. 
	So $(\Ycal \cap \Dcal) \res \omega_2$ is a Kurepa family, and therefore 
	$\Pscr(A) \cap ((\Ycal \cap \Dcal) \res \omega_2)$ is countable. 
	Since $\Pscr(A) \cap \Ccal$ has size $2^\omega$, we can 
	fix a set $a \in (\Pscr(A) \cap \Ccal) \setminus ((\Ycal \cap \Dcal) \res \omega_2)$. 
	Let $M$ be the closure of $a$ under $F$ and the Skolem functions of $\Acal$. 
	Then $M \in \Dcal$, $M$ is closed under $F$, and $M \cap \omega_2 = a$ is 
	not in $(\Ycal \cap \Dcal) \res \omega_2$. 
	Thus, $M \notin \Ycal$.
\end{proof}

\section{A Tree-Thinning Result for Locally Countable Sets}

For finite sequences $\eta$ and $\nu$, we write $\eta \sqsubseteq \nu$ to mean that 
$\eta$ is an initial segment of $\nu$, and $\eta \sqsubset \nu$ to mean that 
$\eta \sqsubseteq \nu$ and $\eta \ne \nu$. 
Throughout the article we consider trees $(T,\sqsubset)$, where $T$ is a downwards closed 
non-empty set of finite sequences. 
For such a tree $(T,\sqsubset)$, we use the following notation:
\begin{itemize}
	\item If $\eta \in T$, then $\Suc_T(\eta)$ denotes 
	the set $\{ a : \eta^{\frown} \langle a \rangle \in T \}$.
	\item $\Split(T)$ is the set of $\eta \in T$ such that $|\Suc_T(\eta)| > 1$.
	\item For each $n < \omega$, $\Split_n(T)$ is the set of $\eta \in \Split(T)$ 
	such that $|\{ \nu \in \Split(T) : \nu \sqsubset \eta \}| = n$.
	\item The tree $T$ is \emph{perfect} if for all $\eta \in T$ there exists $\nu \in \Split(T)$ 
	such that $\eta \sqsubseteq \nu$.
	\item $\lim(T)$ denotes the set of functions $b$ with domain $\omega$ such that for all 
	$n < \omega$, $b \res n \in T$.
	\item For any $\eta \in T$, $T_\eta = \{ \nu \in T : \nu \sqsubset \eta 
	\text{ or } \eta \sqsubseteq \nu \}$.
	\item The \emph{cone topology} on $\lim(T)$ is the topology on $\lim(T)$ 
	with basis equal to the family $\{ \lim(T_\eta) : \eta \in T \}$.
	\item A subset of $\lim(T)$ is \emph{Borel} if it is a member of the $\sigma$-algebra 
	of sets generated by the open sets in the cone topology.
\end{itemize}

The next definition identifies the class of trees of primary interest in this article.

\begin{defn}
	Define $\Tcal$ as the set of all $T$ such that:
	\begin{enumerate}
		\item $T$ is a tree consisting of finite sequences of ordinals in 
		$\omega_2 \cap \cof(\omega_1)$;
		\item for all $\eta \in T$, 
		$\Suc_T(\eta)$ is either a singleton or is a stationary subset of $\omega_2$;
		\item $T$ is perfect.
	\end{enumerate}
\end{defn}

Observe that if $T \in \Tcal$ and $\eta \in T$, then $T_\eta \in \Tcal$.

\begin{defn}
	Let $T, U \in \Tcal$. 
	\begin{enumerate}
		\item Define $U \le T$ to mean that $U \subseteq T$;
		\item Define $U \le^* T$ to mean that $U \le T$ and $U \cap \Split(T) = \Split(U)$.
		\item For all $n < \omega$, define $U \le^*_n T$ to mean that 
		$U \le^* T$ and $\Split_n(T) = \Split_n(U)$.
	\end{enumerate}
\end{defn}

A few observations: Each relation $\le$, $\le^*$, and $\le^*_n$ is transitive. 
If $n < \omega$ and $U \le^* T$, then $U \le_n^* T$ iff for all $m \le n$, 
$\Split_m(T) \subseteq \Split(U)$. 
Consequently, for all $m < n < \omega$, $U \le_n^* T$ implies that $U \le_m^* T$.

The next lemma follows by a standard fusion argument.

\begin{lemma} \label{Lemma: fusion}
	Suppose that $T_n \in \Tcal$ for all $n < \omega$. 
	Assume that $T_{n+1} \le^*_n T_n$ for all $n < \omega$. 
	Then $U = \bigcap \{ T_n : n < \omega \} \in \Tcal$ and for all $n < \omega$, 
	$U \le^*_n T_n$.
\end{lemma}

For the combinatorial result Proposition \ref{Prop: tree thinning} which is needed for 
the main consistency theorem of the article, we use the following coloring property of trees 
(stated in the special case of the objects currently of interest). 
See \cite{rubinshelah} for related results.

\begin{thm}[Shelah ({\cite[Chapter XI, Lemma 3.5]{shelahbook}})] \label{Theorem: Shelah coloring} 
	Suppose that $T \in \Tcal$, $H : \lim(T) \to \omega_1$, and for all $\alpha < \omega_1$, 
	$H^{-1}(\{\alpha\})$ is a Borel subset of $\lim(T)$. 
	Then there exists $U \le^* T$ and there exists 
	$\alpha < \omega_1$ such that for all $b \in \lim(U)$, 
	$H(b) = \alpha$.
\end{thm}

\begin{prop} \label{Prop: tree thinning}
	Suppose that $T \in \Tcal$ and $\langle x_\eta : \eta \in T \rangle$ satisfy:
	\begin{enumerate}
		\item for all $\eta \in T$, $x_\eta \in [\omega_2]^\omega$;
		\item if $\eta \sq \nu$ are in $T$, then $x_\eta \subseteq x_\nu$;
		\item for all $\eta \in \Split(T)$ and for all $\alpha \in \Suc_T(\eta)$, 
		$\alpha \in x_{\eta^{\frown} \langle \alpha \rangle}$. 
	\end{enumerate}
	For any $b \in \lim(T)$, define $x_b = \bigcup \{ x_{b \res n} : n < \omega \}$. 
	Then for any locally countable set $S \subseteq [\omega_2]^\omega$, there exists 
	some $b \in \lim(T)$ such that $x_b \notin S$.
\end{prop}

\begin{proof}
	We define by induction a sequence $\langle T_n : n < \omega \rangle$ satisfying 
	that for all $n < \omega$, $T_{n+1} \le^*_n T_n$. 
	Define $T_0 = T$. 

	Now let $n < \omega$ and assume that $T_n$ is defined. 
	For any $\eta \in \Split_n(T_n)$ and for any 
	$\alpha \in \Suc_{T_n}(\eta)$, define a function 
	$H_{\eta,\alpha} : \lim((T_n)_{\eta^{\frown} \langle \alpha \rangle}) \to \omega_1$ as follows. 
	Since $\alpha$ has cofinality $\omega_1$, 
	fix a strictly increasing and cofinal 
	sequence $\langle \alpha_i : i < \omega_1 \rangle$ in $\alpha$. 
	For any $b \in \lim((T_n)_{\eta^{\frown} \langle \alpha \rangle})$, 
	define $H_{\eta,\alpha}(b)$ as the least $i < \omega_1$ such that 
	$\sup(x_b \cap \alpha) \le \alpha_i$. 
	Note that for any $i < \omega_1$, if $\sup(x_b \cap \alpha) > \alpha_i$ 
	then for some $m < \omega$, $\sup(x_{b \res m} \cap \alpha) > \alpha_i$. 
	Hence, the set $B_i$ of $b$ such that $\sup(x_b \cap \alpha) > \alpha_i$ 
	is an open set in 
	$\lim((T_n)_{\eta^{\frown} \langle \alpha \rangle})$. 
	It follows that for any $i < \omega_1$, 
	$$
	H_{\eta,\alpha}^{-1}(\{ i \}) = \bigcap (\{ B_j : j < i \} \cup 
	\{ \lim((T_n)_{\eta^{\frown} \langle \alpha \rangle}) \setminus B_i \})
	$$
	is a Borel set in 
	$\lim((T_n)_{\eta^{\frown} \langle \alpha \rangle})$. 
	Applying Theorem \ref{Theorem: Shelah coloring}, fix 
	$U_{\eta,\alpha} \le^* (T_n)_{\eta^{\frown} \langle \alpha \rangle}$ 
	and $i_{\eta,\alpha} < \omega_1$ 
	such that for all $b \in \lim(U_{\eta,\alpha})$, $H_{\eta,\alpha}(b) = i_{\eta,\alpha}$. 
	Now the function which maps any $\alpha \in \Suc_{T_n}(\eta)$ to 
	$\alpha_{i_{\eta,\alpha}}$ is regressive, so we can fix a stationary set 
	$S_{\eta} \subseteq \Suc_{T_n}(\eta)$ and some $\gamma_\eta < \omega_2$ 
	such that for all $\alpha \in S_\eta$, $\alpha_{i_{\eta,\alpha}} = \gamma_\eta$. 
	It follows that for all $\alpha \in S_\eta$ and for all 
	$b \in \lim(U_{\eta,\alpha})$, 
	$\sup(x_b \cap \alpha) \le \gamma_\eta$.

	Finally, define 
	$$
	T_{n+1} = \bigcup \{ U_{\eta,\alpha} : \eta \in \Split_n(T_n), \ 
	\alpha \in S_\eta \}.
	$$
	Note that $T_{n+1} \in \Tcal$, $T_{n+1} \le^*_n T_n$, and for all 
	$\eta \in \Split_n(T_{n+1})$, for all $\alpha \in \Suc_{T_{n+1}}(\eta)$, and for all 
	$b \in \lim((T_{n+1})_{\eta^{\frown} \langle \alpha \rangle})$, 
	$\sup(x_b \cap \alpha) \le \gamma_\eta$.
	
	Define $U = \bigcap_n T_n$. 
	Then $U \in \Tcal$ and $U \le^*_n T_n$ for all $n < \omega$ by Lemma \ref{Lemma: fusion}. 
	Build a sequence $\langle \eta_s : s \in {}^{<\omega} 2 \rangle$ by induction on 
	length such that:
	\begin{enumerate}
		\item for all $s \in {}^{<\omega} 2$, 
		$\eta_s \in \Split_{|s|}(U)$;
		\item for each $n < \omega$ and distinct $s, t \in {}^{n} 2$, 
		$\eta_s$ and $\eta_t$ are distinct (and hence incomparable);
		\item for each $s \sqsubset t$ in ${}^{<\omega} 2$, 
		$\eta_s \sqsubset \eta_t$.
	\end{enumerate}
	For any function $f \in {}^{\omega} 2$, 
	define $b_f = \bigcup \{ \eta_{f \res n} : n < \omega \}$, which is in $\lim(U)$.

	We claim that if $f$ and $g$ are distinct elements of ${}^{\omega} 2$, then 
	$x_{b_f} \ne x_{b_g}$. 
	Fix $n < \omega$ such that $f \res n = g \res n$ and $f(n) \ne g(n)$. 
	Let $\eta = \eta_{f \res n} = \eta_{g \res n}$, which is in $\Split_n(U)$. 
	Then also $\eta \in \Split_n(T_n)$ since $U \le^*_n T_n$. 
	Let $\alpha = \eta_{f \res (n+1)}(\dom(\eta))$ 
	and $\beta = \eta_{g \res (n+1)}(\dom(\eta))$. 
	Since $\eta_{f \res n}$ is the largest member of $\Split(U)$ below 
	each of the distinct sequences $\eta_{f \res (n+1)}$ and $\eta_{g \res (n+1)}$, 
	it must be the case that $\alpha \ne \beta$. 
	Without loss of generality, assume that $\alpha < \beta$. 
	Since $b_f$ is in $\lim((T_{n+1})_{\eta^{\frown} \langle \alpha \rangle})$ and 
	$b_g$ is in $\lim((T_{n+1})_{\eta^{\frown} \langle \beta \rangle})$, 
	$\sup(x_{b_f} \cap \alpha) \le \gamma_\eta$ and 
	$\sup(x_{b_g} \cap \beta) \le \gamma_\eta$. 
	But $\alpha \in x_{\eta_{f \res (n+1)}} \subseteq x_{b_f}$, and 
	the fact that $\gamma_\eta < \alpha < \beta$ and 
	$\sup(x_{b_g} \cap \beta) \le \gamma_\eta$ implies that 
	$\alpha \notin x_{b_g}$. 
	So $x_{b_f} \ne x_{b_g}$.
	
	Let $x = \bigcup \{ x_{\eta_s} : s \in {}^{<\omega} 2 \}$. 
	Then $x \in [\omega_2]^\omega$. 
	Also, for all $f \in {}^{\omega} 2$, 
	$x_{b_f} = \bigcup \{ x_{\eta_{f \res n}} : n < \omega \}$ is a subset of $x$. 
	Since $S$ is locally countable, $\Pscr(x) \cap S$ is countable. 
	But $\{ x_{b_f} : f \in {}^{\omega} 2 \}$ has size $2^\omega$. 
	Hence, there exists some $f \in {}^{\omega} 2$ such that 
	$x_{b_f} \notin S$.
\end{proof} 

\section{Review of the $\mathbb{I}$-Condition}

Recall that for an ideal $I$ on a set $S$, we write $\dom(I) = S$ and 
$I^+ = \Pscr(S) \setminus I$. 
For any $A \in I^+$, define $I \res A = I \cap \Pscr(A)$. 
For simplicity, we include in the definition of an ideal $I$ that it is proper 
(that is, $\dom(I) \notin I$) and contains all singletons of elements of $\dom(I)$.

\begin{defn}
	A \emph{tagged tree} is a pair $(T,\mathbf{I})$ such that:
	\begin{enumerate}
		\item $T$ is a tree consisting of finite 
		sequences of ordinals;
		\item $T$ is perfect;
		\item $\mathbf{I}$ is a function with domain $T$ such that for all $\eta \in T$, 
		$\mathbf{I}(\eta)$ is an ideal;
		\item for all $\eta \in T$, $\Suc_T(\eta)$ is a subset of 
		$\dom(\mathbf{I}(\eta))$ and 
		$\Suc_T(\eta)$ is either a singleton or a set in $\mathbf{I}(\eta)^+$.
	\end{enumerate}
	If $\mathbb{I}$ is a set of ideals, then $(T,\mathbf{I})$ 
	is an \emph{$\mathbb{I}$-tree} if for all $\eta \in T$, 
	$\mathbf{I}(\eta) \in \mathbb{I}$.
\end{defn}

Note that (2) and (4) imply that for all $\eta \in T$ there is $\nu \in T$ 
such that $\eta \sqsubseteq \nu$ and $\Suc_T(\nu) \in \mathbf{I}(\nu)^+$.

\begin{defn}
	Let $(T,\mathbf{I})$ and $(U,\mathbf{J})$ be tagged trees. 
	\begin{enumerate}
		\item Define $(U,\mathbf{J}) \le (T,\mathbf{I})$ if 
		$U \subseteq T$ and for all $\eta \in \Split(U)$, 
		$\Suc_U(\eta) \in \mathbf{I}(\eta)^+$ and 
		$\mathbf{I}(\eta) \res \Suc_U(\eta) = \mathbf{J}(\eta) \res \Suc_U(\eta)$.
		\item Define $(U,\mathbf{J}) \le^* (T,\mathbf{I})$ if 
		$(U,\mathbf{J}) \le (T,\mathbf{I})$ and $U \cap \Split(T) = \Split(U)$.
	\end{enumerate}
\end{defn}

\begin{defn} \label{Defn: I-condition}
	Let $\mathbb{I}$ be a non-empty 
	set of ideals such that for all $I \in \mathbb{I}$, 
	$\dom(I)$ is a set of ordinals. 
	A forcing poset $\p$ has the \emph{$\mathbb{I}$-condition} if there exists a function $F$ 
	such that for any $\mathbb{I}$-tree $(T,\mathbf{I})$ and for any 
	function $f : T \to \p$, if $(T,\mathbf{I})$ and $f$ satisfy the following:
	\begin{enumerate}
		\item for all $\eta, \nu \in T$, if $\eta \sqsubseteq \nu$ 
		then $f(\nu) \le_\p f(\eta)$;
		\item for all $n < \omega$ and for all $\eta \in \Split_n(T)$, 
			$$
			F(\eta,w[\eta],\langle f(\nu) : \nu \sqsubseteq \eta \rangle) = 
			\langle \Suc_T(\eta),\mathbf{I}(\eta),\langle f(\eta^{\frown} \langle \alpha \rangle) : 
			\alpha \in \Suc_T(\eta) \rangle \rangle,
			$$
			where $w[\eta] = \{ k < |\eta| : \eta \res k \in \Split(T) \}$;
	\end{enumerate}
	then for every $\mathbb{I}$-tree $(U,\mathbf{J})$ such that 
	$(U,\mathbf{J}) \le^* (T,\mathbf I)$, 
	there exists some $p \in \p$ such that 
	$$
	p \Vdash_\p ``\exists b \in \lim(U) \ 
	\forall n < \omega \ f(b \res n) \in \dot G_\p."
	$$
	Moreover, the domain of $F$ is equal to the set of all triples 
	$\langle \eta,w,\langle p_\nu : \nu \sqsubseteq \eta \rangle \rangle$ such that:
	\begin{itemize}
		\item $\eta$ is a finite sequence of elements of $\bigcup \{ \dom(I) : I \in \mathbb{I} \}$;
		\item $w \subseteq |\eta|$;
		\item for all $\nu \sqsubseteq \xi \sqsubseteq \eta$, 
		$p_\xi \le_{\p} p_\nu$;
	\end{itemize}
	and for all $\langle \eta,w,\langle p_\nu : \nu \sqsubseteq \eta \rangle \rangle$ in the domain 
	of $F$, $F(\langle \eta,w,\langle p_\nu : \nu \sqsubseteq \eta \rangle \rangle)$ 
	is equal to a triple of the form 
	$\langle B,I,\langle q_\alpha : \alpha \in B \rangle \rangle$, 
	where $I \in \mathbb{I}$, $B = \dom(I)$, and for all $\alpha \in B$, 
	$q_\alpha \le_\p p_\eta$.
	\end{defn}

\begin{lemma}[{\cite[Chapter XI, Lemma 4.5]{shelahbook}}] \label{Lemma: sigma closed}
	Any $\omega_1$-closed forcing satisfies the $\mathbb{I}$-condition, for any 
	non-empty family of ideals $\mathbb{I}$.
\end{lemma}

\begin{thm}[{\cite[Chapter XI, Theorem 3.8]{shelahbook}}] \label{Thm: no new reals}
	Suppose that $\p$ is a forcing which satisfies the $\mathbb{I}$-condition, where 
	$\mathbb{I}$ is a non-empty family of $\omega_2$-complete ideals. 
	Then $\p$ preserves $\omega_1$. 
	Moreover, if \textsf{CH} holds, then $\p$ does not add reals.
\end{thm}

We use revised countable support iterations as defined in 
\cite[Chapter X, Section 1]{shelahbook}.

\begin{thm}[{\cite[Chapter XI, Conclusion 6.7]{shelahbook}}, 
{\cite[Proposition 8]{gitikshelah}}] \label{Thm: iteration theorem}
	Suppose that $\langle \p_\alpha,\dot \q_\beta : \alpha \le \kappa, \ \beta < \kappa \rangle$ 
	is a revised countable support iteration, where $\kappa$ is some non-zero ordinal, 
	and $\langle \mathbb{I}_\alpha : \alpha < \kappa \rangle$ is a sequence of 
	non-empty families of ideals. 
	Assume:
	\begin{enumerate}
		\item for all $\alpha < \kappa$, 
		if $\alpha$ is regular and for all $\beta < \alpha$, $|\p_\beta| < \alpha$, then 
		every ideal in $\mathbb{I}_\alpha$ is $\alpha$-complete;
		\item for all $\alpha < \kappa$, 
		if either $\alpha$ is not regular, or if there exists $\beta < \alpha$ such that 
		$|\p_\beta| \ge \alpha$, then there exist cardinals $\mu \le \lambda$ such that: 
		(i) $\lambda^{<\mu} = \lambda$, 
		(ii) for all $\beta < \alpha$ and for all $I \in \mathbb{I}_\beta$, 
		$|\dom(I)| < \mu$, and 
		(iii) for all $\beta \ge \alpha$ 
		and for all $I \in \mathbb{I}_\beta$, $I$ is $\lambda^+$-complete;
		\item for all $\alpha < \kappa$, $\p_\alpha$ forces that $\dot \q_\alpha$ satisfies 
		the $\mathbb{I}_\alpha^*$-condition, where $\mathbb{I}_\alpha^*$ is the family 
		of ideals in $V^{\p_\alpha}$ generated by the ideals in $\mathbb{I}_\alpha$;
		\item for all $\alpha < \kappa$, $\p_\alpha$ forces that every ideal in 
		$\mathbb{I}_\alpha^*$ is $\omega_2^{V^{\p_\alpha}}$-complete.
	\end{enumerate}
	Then $\p_\kappa$ satisfies the $\bigcup \{ \mathbb{I}_\alpha : \alpha < \kappa \}$-condition.
	Moreover, if $\kappa$ is strongly inaccessible and for all $\beta < \kappa$, 
	$|\p_\beta| < \kappa$, then $\p_\kappa$ is $\kappa$-c.c.
\end{thm}

\section{Club Shooting With the $\mathbb{I}$-Condition}

The forcing which we iterate in Section \ref{Section: the main result} 
to obtain our main consistency result is described next.

\begin{defn} \label{Defn: P(A)}
	Let $A \subseteq [\omega_2]^\omega$ be stationary. 
	Define $\p(A)$ to be the forcing consisting of $\subseteq$-increasing 
	and continuous sequences $p = \langle a^p_i : i \le \gamma_p \rangle$, 
	where $\gamma_p < \omega_1$ and $a^p_i \in A$ and $a^p_i \cap \omega_1 < \omega_1$ 
	for all $i \le \gamma_p$, 
	such that for all $i < j \le \gamma_p$, $a^p_i \cap \omega_1 < a^p_j \cap \omega_1$. 
	The ordering on $\p(A)$ is by reverse extension.
\end{defn}

The above forcing was introduced in \cite{fengjechzapletal}, although 
variants of it appear earlier (e.g.\ \cite{FMS}). 
The forcing $\p(A)$ collapses $\omega_2$ and is $\sigma$-distributive. 
Note that $\p(A)$ forces that 
$\cf(\omega_2^V) = \omega_1$ and 
$[\omega_2^V]^\omega \setminus A$ 
is non-stationary in $[\omega_2^V]^\omega$.

Forcings of the form $\p(A)$ cannot necessarily be iterated without collapsing $\omega_1$, 
so we need a stronger property of $\p(A)$ than $\sigma$-distributivity which holds 
when the complement of $A$ is locally countable.

\begin{prop} \label{Prop: verifying I condition}
	Suppose that $S \subseteq [\omega_2]^\omega$ is locally countable. 
	Let $A = [\omega_2]^\omega \setminus S$. 
	Then for any stationary set $B \subseteq \omega_2 \cap \cof(\omega_1)$, 
	the forcing $\p(A)$ has the $\mathbb{I}$-condition, where $\mathbb{I}$ 
	is the singleton consisting of the non-stationary ideal on $\omega_2$ 
	restricted to $B$.
\end{prop}

\begin{proof}
	Note that whenever $(T,\mathbf{I})$ is an $\mathbb{I}$-tree, then $T \in \Tcal$, 
	and $(U,\mathbf{J}) \le^* (T,\mathbf{I})$ iff $U \le^* T$. 
	We define a function $F$ which witnesses that $\p(A)$ has the $\mathbb{I}$-condition. 
	The domain of $F$ consists of triples of the form 
	$(\eta,w,\langle p_\nu : \nu \sqsubseteq \eta \rangle)$, where 
	$\eta$ is a finite sequence of ordinals in $B$, 
	$w \subseteq |\eta|$, and $\langle p_\nu : \nu \sqsubseteq \eta \rangle$ is a 
	sequence of members of $\p(A)$ such that $\nu \sqsubseteq \xi \sqsubseteq \eta$ 
	implies that $p_\xi \le_{\p(A)} p_\nu$. 
	Consider such a triple. 
	Write $p_\eta = \langle a_i : i \le \gamma \rangle$. 
	For each $\alpha \in B$, apply the stationarity of $A$ to 
	pick some $c_\eta(\alpha) \in A$ 
	such that $a_\gamma \cap \omega_1 < c_\eta(\alpha) \cap \omega_1 < \omega_1$ 
	and $a_\gamma \cup \{ \alpha \} \subseteq c_\eta(\alpha)$, 
	and 
	define $q^\eta_\alpha = {p_\eta}^{\frown} \langle c_\eta(\alpha) \rangle$. 
	Note that each $q^\eta_\alpha \in \p(A)$ and $q^\eta_\alpha \le_{\p(A)} p_\eta$. 
	Now define 
	$$
	F(\eta,w,\langle p_\nu : \nu \sqsubseteq \eta \rangle) = 
	\langle B,\mathrm{NS} \res B,
	\langle q^\eta_\alpha : \alpha \in B \rangle \rangle.
	$$
	
	We claim that $F$ witnesses that $\p(A)$ satisfies the $\mathbb{I}$-condition. 
	Consider $(T,\mathbf{I})$ and $f$ which satisfy statements (1) and (2) of 
	Definition \ref{Defn: I-condition}. 
	Let $(U,\mathbf{J})$ be an $\mathbb{I}$-tree such that 
	$(U,\mathbf{J}) \le^* (T,\mathbf{I})$. 
	Then $U \in \Tcal$ and $U \le^* T$. 
	For each $\eta \in U$, write $f(\eta) = \langle a^\eta_i : i \le \gamma_\eta \rangle$ 
	and define $x_\eta = a^\eta_{\gamma_\eta}$. 
	We claim that $\langle x_\eta : \eta \in U \rangle$ satisfies the assumptions of 
	Proposition \ref{Prop: tree thinning}. 
	If $\eta \sqsubseteq \nu$ are in $U$, then $f(\nu) \le_{\p(A)} f(\eta)$ 
	implies that 
	$x_\eta = a^\eta_{\gamma_\eta} \subseteq a^\nu_{\gamma_\nu} = x_\nu$. 
	Suppose that $\eta \in \Split(U)$. 
	Then $\eta \in \Split(T)$. 
	So for some $n < \omega$, $\eta \in \Split_n(T)$. 
	By the definition of $F$, 
	$$
	F(\eta,w[\eta],\langle f(\nu) : \nu \sqsubseteq \eta \rangle) = 
	\langle B,\mathrm{NS} \res B,
	\langle q^\eta_\alpha : \alpha \in B \rangle \rangle,
	$$
	and for all $\alpha \in B$, 
	$q^\eta_\alpha = f(\eta)^{\frown} \langle c_\eta(\alpha) \rangle$, where 
	$a^\eta_{\gamma_\eta} \cup \{ \alpha \} \subseteq c_\eta(\alpha)$. 
	Since $(T,\mathbf{I})$ and $f$ satisfy (2) of Definition \ref{Defn: I-condition}, 
	$$
	\langle B,\mathrm{NS} \res B,
	\langle q^\eta_\alpha : \alpha \in B \rangle \rangle = 
	\langle \Suc_T(\eta),\mathrm{NS} \res B,
	\langle f(\eta^{\frown} \langle \alpha \rangle) : \alpha \in \Suc_T(\eta) \rangle \rangle.
	$$
	Consequently, for all $\alpha \in \Suc_U(\eta)$, 
	$q^\eta_\alpha = f(\eta)^{\frown} \langle c_\eta(\alpha) \rangle$ is equal to 
	$f(\eta^{\frown} \langle \alpha \rangle)$, and in particular, 
	$x_{\eta^{\frown} \langle \alpha \rangle} = c_\eta(\alpha)$, and 
	we know that $\alpha \in c_\eta(\alpha)$. 
	This completes the proof that $\langle x_\eta : \eta \in U \rangle$ 
	is as required.
	
	By Proposition \ref{Prop: tree thinning}, there exists some $b \in \lim(U)$ 
	such that $x_b = \bigcup \{ x_{b \res n} : n < \omega \}$ is not in $S$.  
	It follows that the sequence 
	$$
	p = \Bigl(\bigcup_{n < \omega} f(b \res n)\Bigr)^{\frown} 
	\bigl\langle x_b \bigr\rangle
	$$
	is a condition in $\p(A)$ which extends $f(b \res n)$ for all $n < \omega$. 
	In particular, $p$ forces that $f(b \res n) \in \dot G_{\p(A)}$ for all $n < \omega$.
\end{proof}

The next result follows immediately by Proposition \ref{Prop: verifying I condition} and 
the fact that $\mathbb{I}$-condition forcings preserve stationary subsets of $\omega_1$ 
when every ideal in $\mathbb{I}$ is $\omega_2$-complete 
(\cite[Chapter XI, Claim 8.2]{shelahbook}).

\begin{lemma} \label{Lemma: P(A) preserves stationary sets}
	Suppose that $S \subseteq [\omega_2]^\omega$ is locally countable. 
	Let $A = [\omega_2]^\omega \setminus S$. 
	Then $\p(A)$ preserves stationary subsets of $\omega_1$.
\end{lemma}

Recall the following ideas introduced in \cite{fengjech}. 
A set $A \subseteq [X]^\omega$ is \emph{projective stationary}, where 
$\omega_1 \subseteq X$ and $|X| \ge \omega_2$,  
if for any stationary set $T \subseteq \omega_1$, the set 
$\{ a \in A : a \cap \omega_1 \in T \}$ is stationary in $[X]^\omega$. 
The \emph{Projective Stationary Reflection Principle} (\textsf{PSRP}) 
is the statement that for all regular $\theta \ge \omega_2$ and for any projective stationary set 
$A \subseteq [H(\theta)]^\omega$, there exists a continuous $\in$-chain of length $\omega_1$ 
contained in $A$. 
This principle follows from \textsf{MM} and is equivalent to the Strong Reflection 
Principle ($\textsf{SRP}$) of Todor\v{c}evi\'c (\cite{todorhandwritten}). 

\begin{thm}[{\cite[Theorem 4.4]{fengjechzapletal}}]
	Let $A \subseteq [\omega_2]^\omega$ be stationary. 
	Then $A$ is projective stationary iff the forcing $\p(A)$ preserves stationary 
	subsets of $\omega_1$.
\end{thm}

\begin{cor}
	Suppose that $S \subseteq [\omega_2]^\omega$ is locally countable. 
	Let $A = [\omega_2]^\omega \setminus S$. 
	Then $A$ is projective stationary.
\end{cor}

Recall that \textsf{MM} implies that there does not exist a thin stationary subset 
of $[\omega_2]^\omega$, and hence by Proposition \ref{Prop: SC implies thin} implies 
that $\SC(\omega_2)$ fails. 
An easy consequence of $\textsf{PSRP}$ is that for any projective stationary set 
$A \subseteq [\omega_2]^\omega$, there are stationarily many 
$\alpha \in \omega_2 \cap \cof(\omega_1)$ 
such that $[\alpha]^\omega \setminus A$ is non-stationary in $[\alpha]^\omega$. 
Since the complement of a locally countable set is projective stationary, 
Proposition \ref{Prop: SC implies thin} immediately implies:

\begin{cor}
	$\textsf{SRP}$ implies $\neg \SC(\omega_2)$.
\end{cor}

Recall that the existence of a stationary Kurepa family implies one which is closed 
under initial segments by Lemma \ref{Lemma: Kurepa initial}, and hence one which 
reflects at all uncountable ordinals in $\omega_2$. 
Since any Kurepa family is locally countable, we have:

\begin{cor}
	$\textsf{SRP}$ implies that there does not exist a stationary Kurepa family.
\end{cor}

\section{The Main Result} \label{Section: the main result}

We now prove the main results of the article.

\begin{thm} \label{Thm: main result}
	Suppose that $\kappa$ is a Mahlo cardinal, $\textsf{GCH}$ holds, 
	and $\Diamond(\kappa \cap \mathrm{Inacc})$ holds, 
	where $\kappa \cap \mathrm{Inacc}$ is the set of strongly inaccessible 
	cardinals less than $\kappa$. 
	Then there exists a forcing $\p$ satisfying:
	\begin{enumerate}
		\item $\p$ is $\kappa$-c.c.\ and does not add reals;
		\item $\p$ forces that $\textsf{GCH}$ holds and $\kappa = \omega_2$;
		\item $\p$ forces that whenever $S \subseteq [\omega_2]^\omega$ is 
		locally countable, then there exist stationarily many 
		$\beta \in \omega_2 \cap \cof(\omega_1)$ 
		such that $S \cap [\beta]^\omega$ is non-stationary in $[\beta]^\omega$.
	\end{enumerate}
\end{thm}

\begin{proof}
	Since $\kappa$ is strongly inaccessible, 
	we can fix a bijection $f : \kappa \to V_\kappa$ such that 
	for a club of $\alpha < \kappa$, $f \res \alpha$ is a bijection between 
	$\alpha$ and $V_\alpha$. 
	By transferring a diamond sequence via $f$, there exists a sequence 
	$\langle S_\alpha : \alpha < \kappa \rangle$ satisfying that each 
	$S_\alpha \subseteq V_\alpha$ and for any set $X \subseteq V_\kappa$, there are 
	stationarily many $\alpha \in \kappa \cap \mathrm{Inacc}$ such that 
	$X \cap V_\alpha = S_\alpha$.
	
	We define by recursion a revised countable support forcing iteration 
	$$
	\langle \p_\alpha, \dot \q_\beta : \alpha \le \kappa, \ \beta < \kappa \rangle.
	$$
	Let $\p_0$ be the trivial forcing. 
	Take revised countable support limits 
	at limit stages. 
	Suppose that $\alpha < \kappa$ and $\p_\alpha$ is defined. 
	We split the definition of $\dot \q_\alpha$ into two cases:

	\bigskip

	Case 1: $\alpha$ is strongly inaccessible, 
	for all $i < \alpha$, $|\p_i| < \alpha$, 
	$\p_\alpha \subseteq V_\alpha$, $\p_\alpha$ forces that $\alpha = \omega_2$, 
	and $S_\alpha = \langle \dot x_i : i < \alpha \rangle$ is a sequence of $\p_\alpha$-names 
	such that $\p_\alpha$ forces that $\{ \dot x_i : i < \alpha \}$ is 
	a locally countable subset of $[\alpha]^\omega$.
	
	\bigskip
		
	Case 2: Not Case 1.

	\bigskip
	
	In Case 1, we let $\dot \q_\alpha$ be a $\p_\alpha$-name for the forcing 
	$\p([\omega_2]^\omega \setminus \{ \dot x_i : i < \alpha \})$. 
	In Case 2, we let $\dot \q_\alpha$ be a $\p_\alpha$-name for 
	$\col(\omega_1,\max \{ \omega, |\p_\alpha| \}^{++})$.

	For each $\alpha < \kappa$:
	\begin{itemize}
		\item if $\alpha$ is strongly inaccessible, then let $I_\alpha$ equal 
		$\mathrm{NS}_\alpha \res B_\alpha$, where $B_\alpha = \alpha \cap \cof(\omega_1)$, 
		and let $\mathbb{I}_\alpha = \{ I_\alpha \}$;
		\item if $\alpha$ is not strongly inaccessible, then let 
		$\mu_\alpha = \lambda_\alpha = \max\{ \omega, |\p_\alpha| \}^{+}$, let 
		$I_\alpha = \mathrm{NS}_{\lambda_\alpha^+}$, and let 
		$\mathbb{I}_\alpha = \{ I_\alpha \}$;
		\item let $\dot I_\alpha^*$ be a $\p_\alpha$-name for the ideal 
		generated by $I_\alpha$. 
	\end{itemize}
	This completes the induction. 
	We claim that assumptions (1)--(4) of Theorem \ref{Thm: iteration theorem} hold. 
	Note that for all regular cardinals $\alpha < \kappa$, 
	$\alpha$ is strongly inaccessible iff for all $\beta < \alpha$, 
	$|\p_\beta| < \alpha$, and in that case $I_\alpha = \mathrm{NS}_\alpha \res B_\alpha$ 
	is $\alpha$-complete. 
	So assumption (1) is clear, (2) is routine to check, and (4) holds trivially 
	for non-strongly inaccessible $\alpha < \kappa$. 
	By Lemma \ref{Lemma: sigma closed}, 
	(3) holds for all $\alpha < \kappa$ such that $\dot \q_\alpha$ 
	is forced to be $\omega_1$-closed. 
	Consider a strongly inaccessible cardinal $\alpha < \kappa$. 
	If we assume inductively that the assumptions of Theorem \ref{Thm: iteration theorem} 
	hold for all $\beta < \alpha$, then we can conclude that 
	$\p_\alpha$ is $\alpha$-c.c.\ and forces that $\alpha = \omega_2$. 
	Since $I_\alpha$ is $\alpha$-complete in $V$, it follows that 
	$\dot I_\alpha^*$ is forced to be $\omega_2$-complete 
	in $V^{\p_\alpha}$, which proves (4). 
	Now suppose that we are in Case 1 in the definition of $\dot \q_\alpha$. 
	The fact that $\p_\alpha$ is $\alpha$-c.c.\ easily implies that 
	$\dot I_\alpha^*$ is forced to be 
	equal to $\mathrm{NS}_\alpha \res B_\alpha$. 
	Hence, $\p_\alpha$ forces that 
	$\mathbb{I}_\alpha^* = \{ \mathrm{NS}_{\omega_2} \res B_\alpha \}$. 
	By Proposition \ref{Prop: verifying I condition}, $\p_\alpha$ forces that 
	$\dot \q_\alpha$ has the $\mathbb{I}_\alpha^*$-condition. 
	This completes the verification 
	of the assumptions of Theorem \ref{Thm: iteration theorem}. 
	It follows that 
	$\p = \p_\kappa$ is $\kappa$-c.c., collapses $\kappa$ to become $\omega_2$, and 
	by Theorem \ref{Thm: no new reals} does not add reals and hence forces \textsf{CH}. 
	The preservation of $\textsf{GCH}$ follows by a standard nice name counting argument.

	Suppose for a contradiction that $p \in \p$, $\dot S$ is a $\p$-name for a 
	non-empty locally countable subset of $[\omega_2]^\omega$, and 
	$p$ forces that for a club $C$ of $\beta < \omega_2$, if 
	$\beta$ has cofinality $\omega_1$, then $\dot S \cap [\beta]^\omega$ 
	is stationary in $[\beta]^\omega$. 
	Since $\p$ is $\kappa$-c.c., we may assume that $C$ is in the ground model. 
	Let $\langle \dot x_i : i < \kappa \rangle$ be an enumeration of nice $\p$-names 
	for countable subsets of $\kappa$ such that $\p$ forces that 
	$\dot S = \{ \dot x_i : i < \kappa \}$. 
	Note that $\{ \dot x_i : i < \kappa \} \subseteq V_\kappa$.

	Applying the fact that $\p$ is $\kappa$-c.c., 
	we can fix a club $D_0 \subseteq \kappa$ of cardinals 
	such that for all $\beta \in D_0$, for all $i < \beta$, $\dot x_i$ is 
	a $\p_\beta$-name in $V_\beta$.  
	As $\p_\kappa$ is $\kappa$-c.c.\ and 
	forces that $\kappa = \omega_2$ and 
	$\textsf{CH}$ holds, we can fix a club $D_1 \subseteq \kappa$ 
	such that for all $\beta \in D_1$, for all $\alpha < \beta$, $\p$ forces that 
	$\dot S \cap [\alpha]^\omega \subseteq \{ \dot x_i : i < \beta \}$. 
	On the other hand, for all $\beta \in \kappa \cap \mathrm{Inacc}$, $\p$ forces that 
	$\beta$ has uncountable cofinality. 
	It easily follows that for all $\beta \in D_0 \cap D_1 \cap \mathrm{Inacc}$, 
	$\p$ forces that $\dot S \cap [\beta]^\omega = \{ \dot x_i : i < \beta \}$. 

	Applying the diamond property to the set $\{ (i,\dot x_i) : i < \kappa \}$, 
	find some $\beta \in C \cap \lim(D_0 \cap D_1) \cap \mathrm{Inacc}$ 
	such that $\{ (i,\dot x_i) : i < \beta \} = 
	\{ (i,\dot x_i) : i < \kappa \} \cap V_\beta 
	= S_\beta$. 
	Let $\dot S_\beta^*$ be a $\p_\beta$-name for the set $\{ \dot x_i : i < \beta \}$. 
	By Case 1 in the definition of $\dot \q_\beta$, $\p_{\beta+1}$ 
	(and hence $\p$) forces that $\dot S_\beta^*$ is non-stationary in $[\beta]^\omega$. 
	So $\p$ forces that $\dot S \cap [\beta]^\omega$ is non-stationary in 
	$[\beta]^\omega$, which contradicts the property of the condition $p$.
	\end{proof}

\begin{cor}
	The following are equiconsistent:
	\begin{enumerate}
		\item There exists a Mahlo cardinal.
		\item $\textsf{CH} + \neg \SC(\omega_2)$.
	\end{enumerate}
\end{cor}

\begin{proof}
	Assume that $\kappa$ is a Mahlo cardinal. 
	Then $\kappa$ is Mahlo in $L$. 
	Also, in $L$ we have that \textsf{GCH} and $\Diamond(\kappa \cap \mathrm{Inacc})$ hold. 
	Now force over $L$ with the forcing described in Theorem \ref{Thm: main result} and 
	apply Proposition \ref{Prop: SC implies thin}. 
	The other direction is immediate from Corollary \ref{Cor: Mahlo iff not SC}.
\end{proof}

Note that in the model of (2) above, we also have that there does not exist 
a stationary Kurepa family. 
Namely, if there does, then by Lemmas \ref{Lemma: Kurepa initial} 
and \ref{Lemma: initial segments}, there exists a 
stationary Kurepa family, and hence a locally countable stationary set, 
which reflects at every uncountable ordinal less than $\omega_2$. 
On the other hand, if there does not exist a stationary Kurepa family, then $\SC(\omega_2)$ 
fails by Proposition \ref{Prop: SC implies Kurepa family}.

\begin{cor}
	The following are equiconsistent:
	\begin{enumerate}
		\item There exists a Mahlo cardinal.
		\item There does not exist a stationary Kurepa family.
	\end{enumerate}
\end{cor}


\end{document}